\documentclass[11pt]{amsart}

\usepackage[
  margin=1in
]{geometry}

\usepackage{amscd}
\usepackage{amssymb}
\usepackage{amsmath}
\usepackage{amsfonts}
\usepackage{enumerate}
\usepackage[all,cmtip]{xy}
\usepackage{tikz-cd}
\usepackage{hyperref}
\usepackage{xcolor}
\usepackage{adjustbox}
\usepackage{graphicx}
\usepackage[T1]{fontenc}
\usepackage{lmodern}
\usepackage{mathrsfs}

\newtheorem{thm}{Theorem}[section]

\newtheorem{lem}[thm]{Lemma}
\newtheorem{cor}[thm]{Corollary}

\theoremstyle{definition}
\newtheorem{Def}[thm]{Definition}

\newtheorem{rem}[thm]{Remark}

\newcommand{\Qq}{\mathbb{Q}}
\newcommand{\di}{\mathrm{dim}_{\mathbb{Q}}}
\newcommand{\F}{\mathcal{F}}

\makeatletter
\@namedef{subjclassname@2020}{2020 Mathematics Subject Classification}
\makeatother


\numberwithin{equation}{section}

\title{A unique factorization theorem for rational spaces}

\author[Y. Bai]{Yang Bai}
\address{School of Mathematical Sciences, Nankai University, Tianjin 300071, P.R.China}
\email{1687694204@qq.com}

\author[X. Liu]{Xiugui Liu}
\address{School of Mathematical Sciences and LPMC, Nankai University, Tianjin 300071, P.R.China}
\email{xgliu@nankai.edu.cn}

\author[J. Zha]{Jiaxi Zha}
\address{School of Mathematical Sciences, Nankai University, Tianjin 300071, P.R.China}
\email{1093913699@qq.com}

\begin{document}

\begin{abstract}
	In this paper, we prove that every connected nilpotent rational CW complex with homology of finite type admits a decomposition into a product of indecomposable spaces, unique up to permutation and homotopy equivalence of the factors. As an immediate consequence, if $X$, $Y$ and $Z$ are such spaces and $X\times Y\simeq X\times Z$, then $Y\simeq Z$. This answers a question posed by F\'elix, Halperin and Thomas.
\end{abstract}

\maketitle
\section{Introduction}

The classification of mathematical objects is both a fundamental problem and a powerful tool for understanding their structures. An approach to this problem is to decompose the objects into indecomposable ones and to establish the uniqueness of such decompositions. This approach has played an important role in many areas of mathematics, as exemplified by various forms of the Krull--Schmidt theorem.

In this paper, we study the unique factorization problem in the homotopy category of rational CW complexes equipped with Cartesian products. All spaces are assumed to be CW complexes and all products are taken in the homotopy category of CW complexes. We first recall the definition of indecomposable spaces. 
\begin{Def}
	A non-contractible CW complex $X$ is said to be indecomposable if $X\simeq A\times B$ implies that $A$ or $B$ is contractible.
\end{Def}
The unique factorization problem for rational spaces goes back to the work of Body and Douglas \cite{BD78, BD80}. In \cite{BD78}, they proved that every simply connected formal rational space with finite-dimensional rational homotopy admits a decomposition into a product of indecomposable spaces, unique up to permutation and homotopy equivalence of the factors. Subsequently in \cite{BD80}, they extended this result to simply connected rational spaces with positive weights whose rational homotopy or rational cohomology is finite dimensional. Douglas and Renner \cite{DR81} further extended this result to simply connected rational spaces with positive weights for which the image of the rational Hurewicz homomorphism is finite dimensional.

Our main result generalizes the unique factorization result to connected nilpotent rational spaces with homology of finite type, which form a broad and natural class of spaces in rational homotopy theory. Recall that a rational space $X$ has homology of finite type if $ \di H_n(X;\mathbb{Q})$ is finite for every $n$.
\begin{thm}\label{thm1}
	Every connected nilpotent rational CW complex with homology of finite type admits a decomposition into a product of at most countably many indecomposable CW complexes, unique up to permutation and homotopy equivalence of the factors. 
\end{thm}

\begin{rem}
	Since we work in the homotopy category of rational CW complexes, we take the infinite product to be the CW approximation of the corresponding Cartesian product equipped with the product topology. Although the product in Theorem \ref{thm1} may have infinitely many factors, the decomposition is locally finite in the sense that, for each $n\geq1$, only finitely many factors have nonzero $n$th homotopy group. We also regard the empty product as a point. 
\end{rem}

As an immediate consequence, we obtain the following cancellation property, which gives a positive answer to a question posed by F\'elix, Halperin and Thomas in \cite[Chapter 39, Problem 15]{FHT}.
\begin{cor}
	Let $X$, $Y$ and $Z$ be connected nilpotent rational CW complexes with homology of finite type. If $X\times Y\simeq X\times Z$, then $Y\simeq Z$.
\end{cor}

The main idea of our proof is to establish a homotopy-theoretic analogue of the Fitting decomposition for certain self-maps of indecomposable spaces. A trace argument then allows us to recover the multiplicity of each indecomposable factor, even when the decomposition contains infinitely
many factors. 

\subsection*{Methodology}
The authors used GPT-6.3 Astra to help develop the ideas of the proofs. The authors wrote the entire manuscript and take full responsibility for its mathematical content

\section{Proof of the main theorem}
In what follows, we take all maps and homotopies to be based. All limits, colimits and fibers are understood as homotopy limits, homotopy colimits and homotopy fibers, respectively. Whenever necessary, we take CW approximations of the resulting spaces. Recall that a CW replacement $Y^{\prime}\to Y$ induces a natural bijection $[X,Y^{\prime}]_*\xrightarrow{\cong}[X,Y]_*$ for every CW complex $X$ by \cite[Proposition 4.22]{Hat}. Hence each based map $X\to Y$ lifts to a map $X\to Y'$ up to based homotopy, and such a lift is unique up to based homotopy.

Recall that the Malcev correspondence gives an equivalence of categories
\[\left\{\begin{array}{c}
	\text{uniquely divisible}\\
	\text{nilpotent groups}
	\end{array}\right\}
	\underset{\mathscr{E}}{\overset{\mathscr{L}}{\rightleftarrows}}
	\left\{\begin{array}{c}
	\text{nilpotent Lie algebras}\\
	\text{over }\Qq
	\end{array}\right\}\]
(see \cite[Theorem 5.A.2]{CT}). For a connected space $X$ whose homotopy groups are uniquely divisible nilpotent groups, set $L_n(X):=\mathscr{L}(\pi_n(X))$ for $n\geq1$. In particular, $L_n(X)=\pi_n(X)$ for $n\geq2$, since $\pi_n(X)$ is abelian. Also note that the functors $L_n$ preserve products whenever these products lie in their domain and jointly detect homotopy equivalences. By \cite[Proposition V.3.3]{BK}, $L_n(-)$ is well-defined for connected nilpotent rational spaces.

Let $\F$ denote the class of connected nilpotent rational CW complexes with homology of finite type. Note that $\mathcal F$ is closed under finite products and homotopy retracts, and every factor of a space in $\mathcal F$ also belongs to $\mathcal F$. By \cite[p. 453]{Nei}, $L_n(X)$ is finite-dimensional for $X\in\F$ and $n\geq2$. The Malcev correspondence and the Hurewicz theorem give $L_1(X)/[L_1(X),L_1(X)]\cong H_1(X;\Qq)$. For $X\in\F$, since $H_1(X;\Qq)$ is finite-dimensional and $L_1(X)$ is nilpotent, $L_1(X)$ is also finite-dimensional.

The following lemma plays a key role in proving the existence of decompositions.

\begin{lem}\label{lem:exist}
	Let $X\in\F$ be a non-contractible space, and let $d$ be the least integer with $\pi_d(X)\neq 0$. Then $X$ has an indecomposable factor $P$ with $\pi_d(P)\neq0$.
\end{lem}
\begin{proof}
	Set $X_d:=X$ and $W_d:=\{(A,B)\in\F\times\F \ |\ X_d\simeq A\times B, \ \pi_d(A)\neq0\}$. Since $(X_d,*)\in W_d$, $W_d$ is non-empty. Hence we can choose a pair $(X_{d+1},Y_{d+1})\in W_d$ such that $\di L_d(X_{d+1})$ is minimal. For $k>d$, we inductively define $W_k:=\{(A,B)\in\F\times\F \ |\ X_k\simeq A\times B, \ \pi_d(A)\neq0\}$ and choose a pair $(X_{k+1},Y_{k+1})\in W_k$ such that $\di L_k(X_{k+1})$ is minimal. Moreover, for $k\geq d$, let $p_k\colon X_k\to X_{k+1}$ and $q_k\colon X_k\to Y_{k+1}$ be the corresponding projections. We claim that $\pi_i(Y_{k+1})=0$ for all $i<k$. This is clear for $i<d$. For $d\leq i<k$, since $X_{k+1}$ is a factor of $X_i$ with $\pi_d(X_{k+1})\neq0$, the minimality of $\di L_i(X_{i+1})$ implies that
	\[\di L_i(X_{i+1})\leq\di L_i(X_{k+1})\leq\di L_i(X_k)\leq\di L_i(X_{i+1}).\]
	In particular, $\di L_i(X_{k+1})=\di L_i(X_k)$, which implies that $\pi_i(Y_{k+1})=0$.
	
	Take $P:=\mathrm{colim}(X_d\xrightarrow{p_d}X_{d+1}\xrightarrow{p_{d+1}}\cdots).$ By the above claim and the definition of $X_j$, the canonical map $\pi_i(X_k)\to\pi_i(P)$ is an isomorphism for $i\leq k-1$. In particular, $\pi_d(P)\neq0$. Moreover, the canonical map $X_k\to P$, together with the maps $q_l\circ p_{l-1}\circ\cdots\circ p_k\colon X_k\to Y_{l+1}$ for $l\geq k$, induces a map
	\[\Phi_k: X_k\longrightarrow P\times\prod_{l\geq k}Y_{l+1}.\]
	For each $i\geq1$, choose an integer $N>\max\{i,k\}$. By the definition of $X_l$ and $Y_l$, there is an equivalence
	\[X_k\simeq X_N\times\prod_{k\leq l\leq N-1}Y_{l+1}.\]
	Since $\pi_i(X_N)\to\pi_i(P)$ is an isomorphism for $i\leq N-1$ and $\pi_i(Y_{l+1})=0$ for $l\geq N$, it follows that $\pi_i(\Phi_k)$ is an isomorphism. Since both $N$ and $i$ with $N>\max\{i,k\}$ can be chosen arbitrary large, the Whitehead theorem implies that $\Phi_k$ is an equivalence. In particular, $P$ is a factor of $X=X_d$ and hence belongs to $\F$.
	
	It remains to show that $P$ is indecomposable. Suppose that $P\simeq A\times B$ such that $\pi_d(A)\neq0$. For each $k\geq d$, since $A$ is a factor of $X_k$, the minimality of $\di L_k(X_{k+1})$ implies that
	\[\di L_k(X_{k+1})\leq\di L_k(A)\leq\di L_k(P)\leq\di L_k(X_{k+1}).\]
	Hence $\pi_k(B)=0$ for $k\geq d$. Since $\pi_k(P)=0$ for $k<d$, $B$ is contractible.
\end{proof}

Next, we turn to the uniqueness of decompositions.

\begin{lem}\label{lem:unique}
	Let $X\in\F$ be an indecomposable space equipped with a map $m\colon X\times X\to X$ such that $m\circ\Delta=id_X$, where $\Delta\colon X\to X\times X$ is the diagonal map. Set $a:=m(-,*)$. Then either $a$ is an equivalence or $L_n(a)$ is nilpotent for every $n\geq1$.
\end{lem}
\begin{proof}
	Since $X\in\F$, $L_n(X)$ is finite-dimensional over $\Qq$. Hence we obtain the following direct sum of vector spaces 
	\begin{equation}\label{eq:Fitting}
		L_n(X)=I_n\oplus N_n,\qquad I_n:=\bigcap_{k\geq1}\mathrm{Im}(L_n(a)^k),\qquad N_n:=\bigcup_{k\geq1}\mathrm{Ker}(L_n(a)^k)
	\end{equation}
	by the Fitting decomposition. Set $U:=\mathrm{lim}(\cdots\xrightarrow{a}X\xrightarrow{a}X)$ and $V:=\mathrm{fib}(X\xrightarrow{i}\mathrm{colim}(X\xrightarrow{a}X\xrightarrow{a}\cdots))$, where $i$ is the canonical map from the first term of the sequence to the colimit. Moreover, let $f\colon U\to X$ be the canonical projection onto the rightmost term of the tower and $g\colon V\to X$ be the fiber inclusion.
	
	Next, consider the Milnor exact sequence
	\[0\longrightarrow\mathrm{lim}^1\pi_{n+1}(X)\longrightarrow\pi_n(U)\longrightarrow\mathrm{lim}\pi_n(X)\longrightarrow0.\]
	Since $L_n(X)$ is finite-dimensional for every $n\geq 1$, the images and kernels of the iterates of $L_n(a)$ stabilize. By the Malcev correspondence, the same holds for $\pi_1(a)$. Hence the tower of homotopy groups satisfies the Mittag--Leffler condition in each degree. In particular, $\lim^1\pi_{n+1}(X)$ is zero for every $n\geq 1$ and $U$ is connected. Moreover, since the images and kernels of the iterates of $\pi_1(a)$ stabilize, the Malcev correspondence gives the following isomorphisms 
	\[\mathscr{L}(\mathrm{lim}\pi_1(X))\cong\mathrm{lim}L_1(X)\cong I_1,\qquad \mathscr{L}(\mathrm{colim}\pi_1(X))\cong\mathrm{colim}L_1(X)\cong L_1(X)/N_1\]
	Hence Equation \eqref{eq:Fitting} implies that $L_n(f)$ identifies $L_n(U)$ with $I_n$, since $L_n(a)$ is invertible on $I_n$ and nilpotent on $N_n$. Equation \eqref{eq:Fitting} also implies that the map $L_n(X)\to L_n(\mathrm{colim}(X\xrightarrow{a}X\xrightarrow{a}\cdots))$ is surjective with kernel $N_n$. The long exact sequence of homotopy groups shows that $V$ is connected and that $L_n(g)$ identifies $L_n(V)$ with $N_n$. 
	
	Since $m\circ\Delta=id_X$, the above identifications imply that the composition 
	\[L_n(U)\times L_n(V)\xrightarrow{L_n(f)\times L_n(g)}L_n(X)\times L_n(X)\xrightarrow{L_n(m)}L_n(X)\]
	restricts to $L_n(a)$ on $L_n(U)$ and $1-L_n(a)$ on $L_n(V)$. Again, since $L_n(a)$ is invertible on $I_n$ and nilpotent on $N_n$, this composition is an isomorphism by Equation \eqref{eq:Fitting}. Hence the Whitehead theorem implies that $X\simeq U\times V$, since $U$ and $V$ are connected. Since $X$ is indecomposable, either $U$ or $V$ is contractible, which gives the two alternatives.
\end{proof}

\begin{proof}[Proof of Theorem \ref{thm1}]
	Fix $X\in\F$. First, we prove the existence of the decomposition. Set $X_0:=X$. By Lemma \ref{lem:exist}, as long as $X_{k-1}$ is non-contractible, we can inductively obtain a decomposition $X_{k-1}\simeq P_k\times X_k$ for $k\geq 1$ such that $P_k$ is indecomposable and $L_{d_k}(P_k)\neq 0$, where $d_k$ is the least integer such that $L_{d_k}(X_{k-1})\neq 0$.
	
	If $X_k$ is contractible for some $k$, we obtain the desired decomposition. Otherwise, we show that the connectivity of $X_k$ tends to infinity. For a fixed $n\geq1$, set $b_k=\sum_{l=1}^n\di L_l(X_k)$. If $b_{k-1}>0$, then $d_k\leq n$, which implies that
	\[b_{k-1}-b_k=\sum_{l=1}^n\di L_l(P_k)>0,\]
	since $L_{d_k}(P_k)\neq 0$. Hence $b_N=0$ for some $N$. In particular, $L_n(X_N)=0$ and $L_n(X_k)=0$ for $k>N$, since $X_k$ is a factor of $X_N$ for $k>N$. This further implies that $L_n(P_k)=0$ for $k> N$. Now, the projections give a map $X\to\prod_{k\geq1}P_k$. Applying $L_n(-)$, we obtain that
	\[\prod_{1\leq k\leq N}L_n(P_k)\cong L_n(X)\longrightarrow L_n(\prod_{k\geq1}P_k)\cong\prod_{1\leq k\leq N}L_n(P_k)\]
	is an isomorphism. Since $n$ is arbitrary, we obtain that $X\simeq\prod_{k\geq1}P_k$.
	
	Next, we prove uniqueness. Suppose that $X\simeq\prod_{i\in I}A_i\simeq\prod_{j\in J}B_j$ are two decompositions of $X$ into indecomposable spaces. Denote the corresponding inclusions and projections by
	\[A_i\xrightarrow{u_i}X\xrightarrow{p_i}A_i\qquad \text{and} \qquad B_j\xrightarrow{v_j}X\xrightarrow{q_j}B_j,\]
	respectively, and set 
	\[f_{ij}:=q_j\circ u_i\colon A_i\to B_j,\qquad g_{ij}=p_i\circ v_j\colon B_j\longrightarrow A_i.\]
	For each $j\in J$, let $\mu_j\colon X\times X\to X$ be the unique map satisfying
	\[q_k\circ\mu_j=\begin{cases}
		q_k\circ pr_1, & k=j\\
		q_k\circ pr_2, & k\neq j
	\end{cases}\]
	where $pr_1,pr_2$ are the canonical projections. Hence $\mu_j\circ\Delta=id_X$ and $\mu_j(-,*)=v_j\circ q_j$. Moreover, the map $m_{ij}:=p_i\circ\mu_j\circ(u_i\times u_i)\colon A_i\times A_i\to A_i$ satisfies 
	\[m_{ij}\circ\Delta=p_i\circ\mu_j\circ(u_i\times u_i)\circ\Delta=p_i\circ\mu_j\circ\Delta\circ u_i=id_{A_i}\]
	and $m_{ij}(-,*)=p_i\circ v_j\circ q_j\circ u_i=g_{ij}\circ f_{ij}$. By Lemma \ref{lem:unique}, $g_{ij}\circ f_{ij}$ is an equivalence or $L_n(g_{ij}\circ f_{ij})$ is nilpotent for every $n$. By symmetry, the same conclusion holds for $f_{ij}\circ g_{ij}$.
	
	Let $P$ be a factor occurring in either decomposition. Since $P$ is non-contractible, we may choose $n\geq1$ such that $L_n(P)\neq0$. Write $t_{ij}$ for $\mathrm{tr}(L_n(g_{ij}\circ f_{ij}))=\mathrm{tr}(L_n(f_{ij}\circ g_{ij}))$. If $t_{ij}\neq0$, neither of the two endomorphisms is nilpotent. Hence both $g_{ij}\circ f_{ij}$ and $f_{ij}\circ g_{ij}$ are equivalences, which implies that $f_{ij}$ is an equivalence. In particular, $t_{ij}=0$ whenever $A_i\not\simeq B_j$. Since $L_n(X)$ is finite-dimensional, only finitely many factors in either decomposition have nonzero $n$th homotopy group. Hence the following sums are well-defined and satisfy
	\[id_{L_n(X)}=\sum_{i\in I}L_n(u_i\circ p_i)=\sum_{j\in J}L_n(v_j\circ q_j).\]
	Since $p_i\circ u_i=id_{A_i}$ and $q_j\circ v_j=id_{B_j}$, the above identities imply that
	\[\sum_{j\in J}t_{ij}=\mathrm{tr}(id_{L_n(A_i)})=\di L_n(A_i),\qquad \sum_{i\in I}t_{ij}=\mathrm{tr}(id_{L_n(B_j)})=\di L_n(B_j).\]
	Let $I_P=\{i\in I\ |\ A_i\simeq P\}$ and $J_P=\{j\in J\ |\ B_j\simeq P\}$. Since $X\in\F$, both sets are finite. Since $t_{ij}=0$ whenever $A_i\not\simeq B_j$, we obtain that
	\begin{equation*}
		\begin{split}
			|I_P|\di L_n(P) & =\sum_{i\in I_P}\sum_{j\in J}t_{ij}=\sum_{i\in I_P}\sum_{j\in J_P}t_{ij}\\
			& =\sum_{j\in J_P}\sum_{i\in I_P}t_{ij}=\sum_{j\in J_P}\sum_{i\in I}t_{ij}=|J_P|\di L_n(P).
		\end{split}
	\end{equation*}
	Hence $|I_P|=|J_P|$, since $L_n(P)\neq0$. This proves the uniqueness up to permutation and homotopy equivalence of the factors, since $P$ is arbitrary. 
\end{proof}

\begin{rem}
The finite-type hypothesis in Theorem \ref{thm1} cannot be omitted. Indeed, let $X=K(\bigoplus_{i=1}^{\infty}\Qq,2)$. Since $\bigoplus_{i=1}^{\infty}\Qq\oplus\Qq\cong\bigoplus_{i=1}^{\infty}\Qq$, we have $X\times K(\Qq,2)\simeq X.$ Thus the cancellation property fails in general. Moreover, $X$ admits no decomposition into a product of indecomposable spaces. Indeed, every indecomposable factor of $X$ is equivalent to $K(\Qq,2)$. Such a decomposition would therefore imply that $\bigoplus_{i=1}^{\infty}\Qq\cong \prod_{i\in I}\mathbb{Q}$ for some set $I$, which is impossible since the right-hand side is either finite-dimensional or uncountable.
\end{rem}

\begin{rem}
	The rationality hypothesis in Theorem \ref{thm1} cannot be omitted. Indeed, Hilton and Roitberg \cite{HR} constructed a simply connected closed smooth manifold $E$ such that $S^3\times Sp(2)$ is diffeomorphic to $S^3\times E$, but $Sp(2)\not\simeq E$.
\end{rem}

\end{document}